\documentclass[11pt,letterpaper]{amsart} 
\usepackage[margin=0.9in]{geometry}
\usepackage[rgb]{xcolor}
\usepackage{tikz}
\usepackage[bottom]{footmisc}
\usepackage{nicematrix}
\usepackage{verbatim}
\usepackage{mathtools}
\usepackage{amsmath}
\usepackage{amsxtra}
\usepackage{amscd}
\usepackage{amsthm}
\usepackage{amssymb}
\usepackage{eucal}
\usepackage{float}
\usepackage{mathrsfs}
\usepackage{graphicx}
\usepackage{stmaryrd}
\usepackage{tikz-cd}
\usepackage{mathdots}
\usetikzlibrary{arrows}
\usetikzlibrary{cd}
\usepackage{ytableau}
\usepackage{tikz-cd}
\usetikzlibrary{arrows}
\usetikzlibrary{cd}
\usepackage{caption}
\tikzcdset{every label/.append style = {font = \small}}
\allowdisplaybreaks

\usepackage{latexsym,todonotes}

\PassOptionsToPackage{hyphens}{url}
\usepackage[
  colorlinks=true,
  linkcolor=blue,
  urlcolor=blue,
  linktoc=all
]{hyperref}

\usepackage{xcolor}
\usepackage{hyperref}
\usepackage{soul}
\setstcolor{red}

\hypersetup{
  colorlinks=true,
  allcolors=blue,
  linktoc=all
}

\usepackage[all, cmtip]{xy}

\usepackage{stmaryrd}
\usepackage{color} 

\usepackage{amsrefs}

\newtheorem{thm}{Theorem} [section]
\newtheorem{cor}[thm]{Corollary}
\newtheorem{lem}[thm]{Lemma}
\newtheorem{prop}[thm]{Proposition}

\theoremstyle{definition}
\newtheorem{definition}[thm]{Definition}

\theoremstyle{remark}

\numberwithin{equation}{section}

\begin{document}

\newcommand{\thmref}[1]{Theorem~\ref{#1}}
\newcommand{\secref}[1]{Section~\ref{#1}}
\newcommand{\lemref}[1]{Lemma~\ref{#1}}
\newcommand{\propref}[1]{Proposition~\ref{#1}}
\newcommand{\corref}[1]{Corollary~\ref{#1}}
\newcommand{\remref}[1]{Remark~\ref{#1}}
\newcommand{\eqnref}[1]{(\ref{#1})}
\newcommand{\exref}[1]{Example~\ref{#1}}

 \newcommand{\calA}{\mathcal{A}}
  \newcommand{\calD}{\mathcal{D}}
 \newcommand{\fraksl}{\mathrm{\mathfrak{sl}}}
 \def\calUP{{\mathcal {UP}}}
 \newcommand{\GSp}{\mathrm{GSp}}
 \newcommand{\bbP}{\mathbb{P}}
 \newcommand{\PGSp}{\mathrm{PGSp}}
\newcommand{\PGSO}{\mathrm{PGSO}}
\newcommand{\PGO}{\mathrm{PGO}}
\newcommand{\SO}{\mathrm{SO}}
\newcommand{\GO}{\mathrm{GO}}
\newcommand{\GSO}{\mathrm{GSO}}
\newcommand{\Spin}{\mathrm{Spin}}
\newcommand{\GSpin}{\mathrm{GSpin}}
\newcommand{\Sp}{\mathrm{Sp}}
\newcommand{\PGL}{\mathrm{PGL}}
\newcommand{\GL}{\mathrm{GL}}
\newcommand{\SL}{\mathrm{SL}}
\newcommand{\U}{\mathrm{U}}
\newcommand{\ind}{\mathrm{ind}}
\newcommand{\Ind}{\mathrm{Ind}}
\newcommand{\im}{\mathrm{im}}
\renewcommand{\ker}{\mathrm{ker}}
 \newcommand{\triv}{\mathrm{triv}}
  \newcommand{\std}{\mathrm{std}}
 \newcommand{\Ad}{\mathrm{Ad}}
  \newcommand{\ad}{\mathrm{ad}}
  \newcommand{\Tr}{\mathrm{Tr}}
  \renewcommand{\S}{\mathscr{S}}
  \newcommand{\Y}{\mathbb{Y}}
\newcommand{\End}{\mathrm{End}}
\newcommand{\Ext}{\mathrm{Ext}}
\newcommand{\Mat}{\mathrm{Mat}}
\newcommand{\vol}{\mathrm{vol}}
\newcommand{\bigzero}{\mbox{\normalfont\Large\bfseries 0}}

\newtheorem{innercustomthm}{{\bf Theorem}}
\newenvironment{customthm}[1]
  {\renewcommand\theinnercustomthm{#1}\innercustomthm}
  {\endinnercustomthm}
  
  \newtheorem{innercustomcor}{{\bf Corollary}}
\newenvironment{customcor}[1]
  {\renewcommand\theinnercustomcor{#1}\innercustomcor}
  {\endinnercustomthm}
  
  \newtheorem{innercustomprop}{{\bf Proposition}}
\newenvironment{customprop}[1]
  {\renewcommand\theinnercustomprop{#1}\innercustomprop}
  {\endinnercustomthm}

\newcommand{\bbinom}[2]{\begin{bmatrix}#1 \\ #2\end{bmatrix}}
\newcommand{\cbinom}[2]{\set{\^!\^!\^!\begin{array}{c} #1 \\ #2\end{array}\^!\^!\^!}}
\newcommand{\abinom}[2]{\ang{\^!\^!\^!\begin{array}{c} #1 \\ #2\end{array}\^!\^!\^!}}
\newcommand{\qfact}[1]{[#1]^^!}

\newcommand{\nc}{\newcommand}
\def\C{{\mathbb C}}
\def\R{{\mathbb R}}
\def\Z{{\mathbb Z}}
\def\Q{{\mathbb Q}}
\def\A{{\mathbb A}}
\def\G{{\mathbb G}}
\def\g{{\mathfrak g}}
\def\m{{\mathfrak m}}
\def\k{{\mathfrak k}}
\def\calP{{\mathcal P}}
\def\calI{{\mathcal I}}
\def\calA{{\mathcal A}}
\def\calB{{\mathcal B}}
\def\calF{{\mathcal F}}
\def\calM{{\mathcal M}}
\def\calN{{\mathcal N}}
\def\calT{{\mathcal T}}
\def\calJ{{\mathcal J}}
\def\calH{{\mathcal H}}
\def\calR{{\mathcal R}}
\def\calFJ{{\mathcal {FJ}}}
\def\calS{{\mathcal S}}
\def\calW{{\mathcal W}}
\def\p{{\mathfrak p}}
\def\sl{{\mathfrak sl}}
\def\su{{\mathfrak su}}
\def\h{{\mathfrak h}}
\def\O{{\mathbb O}}
\def\OO{{\mathcal O}}
\def\tm{{\times}}
\def\sm{{\setminus}}
\def\oomm{{\overline{\omega}}}
\def\D{{\delta}}
\def\Om{{\Omega}}
\newcommand{\e}{{\epsilon}}

\newcommand{\calZ}{\mathcal{Z}}
\newcommand{\omm}{{\omega}}
\newcommand{\RR}{\right}
\newcommand{\LL}{\left}
\newcommand{\floor}[1]{\lfloor #1 \rfloor}
\newcommand{\pair}[1]{\langle {#1} \rangle}

\newcommand{\frakg}{\mathfrak{g}}
\newcommand{\frakgl}{\mathfrak{gl}}
\newcommand{\frakso}{\mathfrak{so}}
\newcommand{\fraksp}{\mathfrak{sp}}
\newcommand{\frako}{\mathfrak{o}}
\newcommand{\fraka}{\mathfrak{a}}
\newcommand{\fraku}{\mathfrak{u}}
\newcommand{\frakp}{\mathfrak{p}}
\newcommand{\fraksu}{\mathfrak{su}}
\newcommand{\frakh}{\mathfrak{h}}
\newcommand{\V}{{\Vert}}
\newcommand{\ord}{\rm {ord}}
\newcommand{\Stab}{Stab}
\newcommand{\Sym}{\operatorname{Sym}}
\newcommand{\tr}{\mathrm{tr}}
\newcommand{\Lie}{\mathrm{Lie}}
\newcommand{\rank}{\mathrm{rank}}
\newcommand{\one}{\mathbf 1}
\newcommand{\dd}{\,d}
\newcommand{\val}{\operatorname{val}}
\newcommand{\bc}{\underline{\chi}}
\newcommand{\bg}{\underline{g}}
\newcommand{\bC}{\underline{C}}
\newcommand{\bM}{\underline{M}}

\newcommand{\innerproduct}[2]{\langle #1, #2 \rangle}
\newcommand{\HSpin}{\mathrm{HSpin}}
\newcommand{\pr}{\mathrm{pr}}
\newcommand{\GU}{GU}
\newcommand{\SU}{SU}
\newcommand{\Orth}{O}
\newcommand{\glue}{glue}
\newcommand{\diag}{\operatorname{diag}}
\newcommand{\charf}{char}

\newcommand{\ff}{B}


\nc{\etab}{\eta^{\bullet}}
\newcommand{\Iblack}{\I_{\bullet}}
\newcommand{\wb}{w_\bullet}
\newcommand{\UIblack}{\U_{\Iblack}}

\newcommand{\blue}[1]{{\color{blue}#1}}
\newcommand{\red}[1]{{\color{red}#1}}
\newcommand{\green}[1]{{\color{green}#1}}
\newcommand{\white}[1]{{\color{white}#1}}

\newcommand{\dvd}[1]{t_{\odd}^{{(#1)}}}
\newcommand{\dvp}[1]{t_{\ev}^{{(#1)}}}
\newcommand{\ev}{\mathrm{ev}}
\newcommand{\odd}{\mathrm{odd}}
\newcommand{\Wc}{W^\circ}
\newcommand{\Wpc}{W'{}^\circ}
\newcommand{\Wzc}{W'_0{}^\circ}

\newcommand\TikCircle[1][2.5]{{\mathop{\tikz[baseline=-#1]{\draw[thick](0,0)circle[radius=#1mm];}}}}

\newcommand{\commentcustom}[1]{}

\raggedbottom

\title[Unramified $(k,c)$-functions:  A generating function approach]
{Unramified $(k,c)$-functions:  A generating function approach}

\author{Colin Jia Sheng Loh}
 \address{Department of Mathematics, National University of Singapore, 10 Lower Kent Ridge Road, Singapore 119076}
\email{colinloh@u.nus.edu}

\author{Itay Pikaz}
\address{Faculty of Mathematical Sciences, Weizmann Institute of Science,
76100 Rehovot, Israel}
\email{itay.pikaz@weizmann.ac.il}

\begin{abstract}
    In this article, we will provide a generating function identity for the unramified $(k,c)$-function $W_{k,c}^\circ$. As applications of this identity, we will evaluate the local unramified Ginzburg-Rallis type integrals as well as Kaplan's integrals introduced in \cite{MWZ,GinzburgEulerian} and \cite{Kaplan} respectively, and generalise the construction of new-way integrals for general linear groups in \cite{BFG}.
\end{abstract}

\maketitle
\setcounter{tocdepth}{1}
\tableofcontents
\section{Introduction}
In the construction of integral representation of $L$-functions, the study of unique models of representations is a significant area of research. 
Well-known examples of unique models include the Whittaker model and the Shalika model. For examples of the use 
of these models in the construction of integral representations of $L$-functions, we refer the reader to \cite{JPSS} and \cite{FJ,JS}.

Following \cite{CFGK}, we consider the following family of models. Let $F$ be a non-Archimedean local field of characteristic zero. Given integers $k,c\geq 1$, we construct a unipotent subgroup $N_{(c^k)}\subset \GL_{kc}(F)$ and a character $\psi_{k,c}$ of $N_{(c^k)}$. The precise definitions of $N_{(c^k)}$ and $\psi_{k,c}$ are recalled in Section \ref{sec: review}. Let $\pi$ be an admissible representation of $\GL_{kc}(F)$. A $(k,c)$-functional of $\pi$ is a non-zero element of $\operatorname{Hom}_{N_{(c^k)}}(\pi, \psi_{k,c})$. While the $(k,c)$-model is not unique for arbitrary $\pi$, the space $\operatorname{Hom}_{N_{(c^k)}}(\pi, \psi_{k,c})$ is  one-dimensional for certain choices of $\pi$. Such choices include the Speh representation $\Delta(\tau,c)$, where $\tau$ is a generic representation of $\GL_k(F)$.

The $(k,c)$-models of Speh representations are a crucial ingredient in the generalised doubling method of \cite{CFGiK}. We also note that the case $c=1$ is the Whittaker model, while the case $k=2$ is the Shalika model. Moreover, $(k,c)$ models are a special case of the generalised Whittaker models attached to nilpotent orbits introduced in \cite{MW}. It is proven in \cite{CFGK} that the nilpotent orbit attached to $(k,c)$-model is the unique maximal orbit in the wavefront set of $\Delta(\tau,c)$.

\subsection{Works on formulas for unramified $(k,c)$-functions}
\label{sec: Works on formulas for unramified (k,c)-functions}

Unramified computations are a crucial step in the construction of integral representations of $L$-functions. When such integral representations involve $(k,c)$-models, the unramified computation involves the unramified $(k,c)$-functions, which we now define. Assume henceforth that $\tau$ is unramified. Fix a nonzero spherical vector  $v \in \Delta(\tau,c)$ and a nonzero $(k,c)$ functional $\lambda \in \operatorname{Hom}_{N_{(c^k)}}(\Delta(\tau, c), \psi_{k,c})$, the unramified $(k,c)$-function is defined as $W_{k,c}^\circ(g) = \lambda(\Delta(\tau,c)(g) v)$.

One approach for dealing with such unramified computations is by giving an explicit formula for $W_{k,c}^\circ(g)$.
For instance, when $c=1$ the function $W_{k,1}^\circ$ is the usual unramified Whittaker function of $\tau$, and such an explicit formula is derived by Shintani \cite{Sh}.
This formula has been generalised to arbitrary quasi-split reductive groups by Casselman-Shalika \cite{CS}.
Similarly for $k=2$, Sakellaridis \cite{Sak06} (see also the works of Bump-Beineke \cite{BB} and F. Sato \cite{FSato}) has derived an explicit formula for the unramified Shalika function $W_{2,c}^\circ$.
Moreover for arbitrary $k,c$, Zelingher \cite{Zelingher} has obtained an explicit formula for $W_{k,c}^\circ(g)$
where $g$ is a block diagonal matrix of the form $\diag(h, I_{(k-1)c})$ and $h \in \GL_c(F)$.

These explicit formulas are sufficient for the computation of some unramified local integrals, such as the unramified generalised doubling integral \cite{CFGiK} and the unramified Ginzburg-Kaplan integral \citelist{\cite{GinzburgTensorProduct} \cite{CFK}*{Appendix~A}}. 
However, it seems that a general explicit formula for $W_{k,c}^\circ(g)$ is out of reach.
See \cite[Section 2.4.1]{Zelingher} for a more detailed discussion.

\subsection{The generating function approach}
\label{sec: A generating function approach}
Another approach for dealing with unramified integrals is via the use of generating functions. This approach has found much success in the computation of unramified integrals involving non-unique models \cite{PSR, BFG, GinzburgGF,GinzburgTensorProduct}.

In this paper, we develop this method for integrals involving unramified $(k,c)$ functions. We will consider an explicit smooth bi-$\GL_{kc}(\OO_F)$-invariant function $b_{\tau,s,kc}$ on $\GL_{kc}(F)$ that generates the local unramified tensor $L$-function. We then show that $W_{k,c}^\circ(g)$ can be computed from the $(N_{(c^k)}, \psi_{k,c})$ Fourier coefficient of $b_{\tau,s,kc}$.
As applications of this identity, we compute several unramified integrals appearing in the literature. It would be interesting if one can provide a similar generating function representation for spherical functions of other unique models corresponding to other reductive groups. We plan to study these in the future. 

A closely related computation involving an unramified $(k,c)$ function was carried out by Ginzburg \cite{GinzburgGF} in his proof of a conjecture of Bump and Friedberg \cite[Conjecture 1.2]{BF}.
In the covering group setting considered there,
the role of the Speh representation $\Delta(\tau,c)$ is replaced by $\Theta_{kc}^{(k)}$, the theta representation of the $k$-fold Kazhdan-Patterson cover $\GL_{kc}^{(k)}(F)$. As in the case of $\Delta(\tau,c)$ the unique maximal orbit attached to $\Theta_{kc}^{(k)}$ is the orbit corresponding to $(k^c)$.

One drawback in applying the generating function method is the need to `guess' the correct generating function \cite[p. 78]{BFG}. More precisely, one needs to know which local $L$-function a given unramified local integral is expected to represent.
Nevertheless, the recent relative Langlands duality proposed by
Ben-Zvi, Sakellaridis and Venkatesh \cite{BZSV} provides a conjectural framework for making such predictions \citelist{\cite{BZSV}*{Conjecture 14.3.5} \cite{MWZ}*{Conjecture 1.5}}. We will illustrate this connection with an example in Section \ref{sec: Ginzburg-Rallis type integrals}.

We now give a summary of the outline of this paper. In Section \ref{sec: review}, we will provide a review of the $(k,c)$-model including the definition of the spherical $(k,c)$-function $W_{k,c}^\circ$ and the $(\GL_n, \tau)$-generating function $b_{\tau,s,n}$. In Section \ref{sec: Godement sections and main result}, we will state the main result (Theorem \ref{thm: main thm} and Corollary \ref{cor: spherical section Whittaker formula}) and provide a proof in Section \ref{sec: Proof of main theorem}. Lastly in Section \ref{sec: Applications}, we will evaluate the unramified local integrals introduced in \cite[Section 6.1]{MWZ} and \cite[Section 5]{GinzburgEulerian} involving the Ginzburg-Rallis model on $\GL_6$, as well as Kaplan's integrals introduced in \cite{Kaplan}, and generalise the construction of new-way integrals for $\GL_{rn}$ in \cite{BFG} to those of $\GL_{(k+r)c} \tm \PGL_{k}$ for $k,c\geq2$ and $r\geq1$.

\subsection{Acknowledgements}
\label{sec: Acknowledgements}
C. J.S Loh would like to thank Yuanqing Cai, Wee Teck Gan and Lei Zhang for providing advice
and helpful discussions. Additionally, he would like to thank David Ginzburg and Elad Zelingher for sharing insights on their work \cite{GinzburgGF} and \cite{Zelingher} respectively.
\par I. Pikaz would like to thank Dmitry Gourevitch and Erez Lapid for their support, as well as many helpful mathematical discussions.


\subsection{AI disclosure}
\label{sec: AI Usage}
ChatGPT (OpenAI) and Claude (Anthropic) were used to proofread the manuscript as well as identify and correct errors in earlier versions.
All mathematical content and references were verified by the authors, who take full responsibility for the manuscript.

\section{Review of $(k,c)$ models and generating functions}
\label{sec: review}
Throughout, let $F$ be a nonarchimedean local field of characteristic zero, with ring of integers $\OO$, uniformizer $\varpi$, and residue cardinality $q$ where $|\varpi| = q^{-1}$. Set $G_n = \GL_n(F), K_n = \GL_n(\OO)$, $\nu(g) = |\det g|$ and define
\begin{align}
\label{eqn: E(a,b)}
    E(a,b)= \begin{pmatrix}
        0_{a,b-a} & I_a
    \end{pmatrix} \in \Mat_{a,b}(F), && a \leq b.
\end{align}
For a rectangular matrix $A \in \Mat_{a,b}(F)$, we write $\e(A) = 1_{\Mat_{a,b}(\OO)}(A)$, where $1_{X}$ is the indicator function of $X$. For matrices $A_1,\dots,A_r$, we write $\operatorname{antidiag}(A_1,\dots,A_r)$ for the block matrix with $A_i$ in block position $(i,r+1-i)$ for $1\leq i\leq r$ and zero blocks elsewhere. Let $\psi: F \to \C^\tm$ be an additive character of conductor $\OO$. 
We normalise the measures by $\operatorname{vol}(K_n) = \operatorname{vol}(\Mat_{a,b}(\OO)) = 1$.
For a composition $\mathbf n = (n_1,\dots, n_r)$ of $n$, let $P_{\mathbf n} = M_{\mathbf n} N_{\mathbf n}$ be the standard parabolic subgroup of $G_n$ consisting of block upper triangular matrices with diagonal block sizes $n_1,\dots, n_r$. In particular, $P_{(c^k)} \subset G_{kc}$ has $k$ diagonal blocks of size $c$ and its Levi subgroup is isomorphic to $G_c^k$. We write $B_k = P_{(1^k)}$ for the upper triangular Borel subgroup of $G_k$. For $P = P_{\mathbf n}$, we let $\delta_P$ denote its modular character.

Set $\tau = \tau_k = \Ind_{B_k}^{G_k}(\chi_1 \otimes \cdots \otimes \chi_k)$
to be an irreducible unramified principal series of $G_k$, for unramified characters $\chi_i: F^\tm \to \C^\tm$, and let $\omega_\tau$ be its central character. 
Throughout, unless otherwise stated, we also assume all inductions are normalised.
Let $k\geq1$ and $c\geq1$ and assume that $\chi_i\chi_j^{-1} \neq \nu^{\pm m}$ for $1 \leq i < j \leq k, 1 \leq m \leq c$.
The unramified Speh representation $\Delta(\tau, c)$ of $G_{kc}$ is irreducible and
\begin{align*}
    \Delta(\tau, c) \cong \Ind_{P_{(c^k)}}^{G_{kc}}
((\chi_1 \circ \det) \otimes \cdots \otimes(\chi_k \circ \det)).
\end{align*}
Let $N_{(c^k)}$ and $\GL_{c}^\Delta(F)$ be the following subgroups of $\GL_{kc}(F)$ given by
\begin{align*}
    N_{(c^k)} =& \LL\{n(X)=\LL(\begin{smallmatrix}
        I_{c} & X_{1,2} & \ast & \ast & \ast\\
        &I_{c} & X_{2,3} &\ast &\ast\\
        &&\ddots&\ddots &\ast\\
        &&&I_{c} &X_{k-1,k}\\
        &&&&I_{c}
    \end{smallmatrix}\RR): X_{i,j} \in \Mat_{c}(F) \RR\},\\
    \GL_{c}^\Delta(F) 
    =& \{\diag(h,\dots,h): h \in \GL_{c}(F)\}.
\end{align*}
Setting $S_{k,c} = \GL_{c}^\Delta(F) N_{(c^k)}$, we define $\Psi_{k,c}: S_{k,c} \to \C^\tm$ (resp. $\psi_{k,c}: N_{(c^k)}\to \C^\tm$) by
\begin{align*}
    \Psi_{k,c}(\diag(h,\dots, h) n(X)) = \psi_{k,c}(n(X)) := \psi(\tr(X_{1,2} + \cdots + X_{k-1,k})).
\end{align*}
Let $V$ be the space of $\Delta(\tau,c$) and fix a nonzero functional $\lambda \in \operatorname{Hom}_{N_{(c^k)}}(\Delta(\tau,c), \psi_{k,c})$. The $(k,c)$-model of $\Delta(\tau,c)$, denoted by $\mathcal W(\Delta(\tau,c), \psi_{k,c})$, is the space of functions on $G_{kc}$ defined by $W_v(g) = \lambda(\Delta(\tau,c)(g) v)$ for $v \in V$. The model is independent of choice of $\lambda$ as the space of $(k,c)$-functional is one-dimensional \cite{CFGK}.  
The right $K_{kc}$-invariant subspace of this model is denoted by $\mathcal W(\Delta(\tau,c), \psi_{k,c})^{K_{kc}}$, spanned by the spherical $(k,c)$-function $W_{k,c}^\circ$. 
This function also satisfies
\begin{align*}
    W_{k,c}^\circ
    (\diag(h,\dots, h) n(X) g\kappa)
    =
    \omega_\tau(\det h)
    \psi_{k,c}(n(X))
    W_{k,c}^\circ(g),
\end{align*}
for $h \in G_{c}, n(X) \in N_{(c^k)}, g \in G_{kc}, \kappa \in K_{kc}$, such that $W_{k,c}^\circ(e) = 1$.

Let $s \in \C$ and an unramified character $\chi :F^\tm \to \C^\tm$, we define the $(G_n,\chi)$-generating function as
\begin{align}
    \label{eqn: G-n Generating Fn}
    \Delta_{\chi,s,n}(g) := \e(g) \nu(g)^{s+(n-1)/2} \chi(\det g), && g \in G_n.
\end{align}
For an unramified principal series $\pi$ of $G_n$ and its normalised spherical matrix coefficient $\sigma_\pi: G_n \to \C$ such that $\sigma_\pi(e) =1$, we have the following identity in \cite[Lemma 6.10]{GJ} and \cite[Proposition 2.1]{BFG} 
\begin{align}
\label{eqn: GJ-1Delta}
    \int_{G_n}
    \Delta_{\chi,s,n}(g)
    \sigma_\pi(g) \, dg
    =
    L(s, \pi \otimes \chi)
\end{align}
for $\operatorname{Re}(s)\gg0$. Moreover under the convolution convention,
\begin{align*}
    (f_1 \ast f_2)(g) := \int_{G_n} f_1(x) f_2(x^{-1}g) \, dx,
\end{align*}
we have the following definition.
\begin{definition}
    \label{defn: (Gn-tau)-generating function}
    Let $\tau = \tau_k = \Ind_{B_k}^{G_k}(\chi_1 \otimes \cdots \otimes \chi_k)$ and let $n \geq1$. The $(G_n, \tau)$-generating function $b_{\tau,s,n}$ is defined by
    \begin{align*}
        b_{\tau,s,n} := 
        \Delta_{\chi_1,s,n} 
        \ast \cdots \ast
        \Delta_{\chi_k,s,n}.
    \end{align*}
\end{definition}
We will explain how $b_{\tau,s,n}$ gives integral representations of the local unramified $L$-functions $L(s, \pi \tm \tau)$.
For the sake of generality, we introduce the following class of functions.
\begin{definition}
    \label{defn: pi-spherical}
    Let $\pi$ be an irreducible unramified representation of $G_n$ and let $f : G_n \to \C$ be a smooth function of moderate growth. We say that $f$ is $\pi$-spherical if $f(e)=1$ and for all $x,y\in G_n$, 
    \begin{align*}
        \int_{K_n} f(xky) \, dk = f(x) \cdot \sigma_\pi(y).
    \end{align*}
\end{definition}
Note that the spherical matrix coefficient $\sigma_\pi$ is itself $\pi$-spherical. Similarly, the unramified $(k,c)$-function $W_{k,c}^\circ$ of $\Delta(\tau,c)$ is $\Delta(\tau,c)$-spherical, where the moderate growth of $W_{k,c}^\circ$ follows from \cite[Theorem 6.5]{Kaplan}. With these, we have the following proposition.
\begin{prop}
\label{prop: GF L(s,pi x tau)}
    Let $\pi$ be an irreducible unramified representation of $G_n$ and let $f_\pi$ be a $\pi$-spherical function. Then for $\operatorname{Re}(s)\gg0$ we have
    \begin{align*}
        \int_{G_n} 
        b_{\tau,s,n}(g)
        f_\pi(g) \, dg
        = L(s, \pi \tm \tau).
    \end{align*}
\end{prop}
\begin{proof}
    Let $\operatorname{Re}(s)\gg0$. Since both $\pi$ and $\tau$ are unramified,  $ L(s, \pi \tm \tau) = 
        \prod_{i=1}^k
        L(s, \pi \otimes \chi_i)$. 
    Therefore, it remains to show that for all $k\geq1$, we have
    \begin{align}
    \label{eqn: GF L(s, pi x tau)}
        \int_{G_n}
         (\Delta_{\chi_1,s,n} 
        \ast \cdots \ast
        \Delta_{\chi_k,s,n})(g)
        f_\pi(g) \, dg
        = 
        \prod_{i=1}^k L(s, \pi \otimes \chi_i).
    \end{align}
    Indeed for $k=1$ and $f_\pi = \sigma_\pi$, the identity is precisely \eqref{eqn: GJ-1Delta}.
    Moreover since $f_\pi$ is $\pi$-spherical, then by a change of variable and normalisation of measures we obtain
    \begin{align*}
        \int_{G_n} 
        \Delta_{\chi_1,s,n}(g)
        f_\pi(g) \, dg
        =
        \int_{G_n}
        \Delta_{\chi_1,s,n}(g)
        \int_{K_n}
        f_\pi(kg)\, dk \,d g 
        = 
        \int_{G_n}
        \Delta_{\chi_1,s,n}(g) 
        \sigma_\pi(g) \, dg  
        =
        L(s, \pi \otimes \chi_1).
    \end{align*}
    Now assume by induction that the claim holds for $k-1$. The following argument is based on the proof of Proposition 2.1 of \cite{BFG}. Let $\tau' = \Ind_{B_{k-1}}^{G_{k-1}}(\chi_2 \otimes \cdots \otimes \chi_k)$ and by definition $b_{\tau,s,n} = \Delta_{\chi_1,s,n} \ast b_{\tau',s,n}$. Thus, the left hand side of \eqref{eqn: GF L(s, pi x tau)} evaluates to 
    \begin{align*}
        \int_{G_n}
        (\Delta_{\chi_1,s,n} 
        \ast
        b_{\tau',s,n})(g) 
        f_\pi(g)
        \,dg
        =&
        \int_{G_n}
        \int_{G_n}
        \Delta_{\chi_1,s,n}(x)
        b_{\tau',s,n}(y)
        f_\pi(xy)\,dy\, dx.
    \end{align*}
    Then using the $K_n$-invariance of each of the factors in the integrand and by a similar argument to the proof of the case $k=1$ in \cite[Lemma 6.10]{GJ}, we have
    \begin{align*}
        \int_{G_n}
        \int_{G_n}
        \Delta_{\chi_1,s,n}(x)
        b_{\tau',s,n}(y)
        f_\pi(xy)\,dy\, dx
        =& 
        \int_{G_n}
        b_{\tau',s,n}(y)
        \int_{G_n}
        \int_{K_n}
        \Delta_{\chi_1,s,n}(x)
        f_\pi(xky) \, dk \,dx \, dy.
    \end{align*}
    As $f_\pi$ is $\pi$-spherical, the above integral can be written as
    \begin{align*}
        \int_{G_n}
        b_{\tau',s,n}(x) 
        f_\pi(x)\, dx
        \cdot
        \int_{G_n}
        \Delta_{\chi_1,s,n}(y)
        f_\pi(y)\, dy
    \end{align*}
    and the claim follows from the case $k=1$ and the induction hypothesis.
\end{proof}

\section{Godement sections and main result}
\label{sec: Godement sections and main result}
In this section, we will explain how the generating function $b_{\tau, s, kc}$ can be used to compute $W_{k,c}^\circ$.
\begin{thm}
\label{thm: main thm}
    For all $s \in \C$, $g \in G_{kc}$ and $k,c\geq1$, we have the following identity
    \begin{align*}
        \int_{N_{(c^k)}}
        b_{\tau,s,kc}(ug) \psi_{k,c}(u)^{-1}\, du 
        =
        \e(E(c,kc) g)
        \nu(g)^{s + \frac{c-1}{2}}
        W_{k,c}^\circ(g), && g \in G_{kc},
    \end{align*}
    where $b_{\tau,s,kc} =
         \Delta_{\chi_1,s,kc} \ast \cdots \ast
          \Delta_{\chi_k,s,kc}$ and $E(c, kc)$ is as defined in \eqref{eqn: E(a,b)}.
\end{thm}
Moreover, given that $\Delta_{\chi,s,kc}= \nu^{s} \Delta_{\chi, 0, kc}$ and $b_{\tau,s,kc} = \nu^s b_{\tau,0,kc}$, we can remove the dependence on $s$ to obtain
    \begin{align*}
        \int_{N_{(c^k)}}
        b_{\tau,0,kc}(ug)
        \psi_{k,c}(u)^{-1}\, du 
        =
        \e(E(c,kc)g) 
        \nu(g)^{(c-1)/2}
        W_{k,c}^\circ(g).
    \end{align*}
We will provide a proof of Theorem \ref{thm: main thm} in Section \ref{sec: Proof of main theorem}. For the remainder of this section, we will discuss a consequence of Theorem \ref{thm: main thm}.
Suppose $k\geq2$. For $s \in \C$, let 
\begin{align*}
    I_{((k-1)c,c)}(s;\tau) := \Ind_{P_{((k-1)c,c)}}^{G_{kc}}
    \D_{P_{((k-1)c,c)}}^s
    (\mathbf 1 \otimes \omega_\tau^{-1})
\end{align*}
be the unnormalised induced representation of $G_{kc}$. 
Following a construction similar to that of Humphries \cite{Humphries}, we define the unnormalised Godement section as
\begin{align}
\label{eqn: unnormalised Godement section}
    F_{k,c}(g,s,\omega_\tau) = 
    \nu(g)^{cs}
    \int_{G_{c}}
    \e(h E(c,kc) g)
    \nu(h)^{cks}
    \omega_\tau(\det h)\, dh.
\end{align}
For $\operatorname{Re}(s)\gg0$, the integral above converges absolutely and $F_{k,c}(\cdot,s,\omega_\tau) \in I_{((k-1)c,c)}(s;\tau)^{K_{kc}}$. A direct computation gives
\begin{align*}
    F_{k,c}(e,s,\omega_\tau) = \prod_{j=0}^{c-1}
L(kcs-j, \omega_\tau) \neq0.
\end{align*}
Let $f_{s,\omega_\tau;k,c}^\circ \in I_{((k-1)c,c)}(s;\tau)^{K_{kc}}$ be the unique normalised spherical function satisfying $f_{s,\omega_\tau;k,c}^\circ(e) = 1$. Recall that for all  $a \in G_{(k-1)c}, b \in G_{c}$, $g \in G_{kc}$, and $\kappa \in K_{kc}$,
\begin{align}
\label{eqn: f-s-omega-tau;k,c-0}
    f_{s,\omega_\tau;k,c}^\circ(\begin{pmatrix}
        a & \ast\\ & b
    \end{pmatrix}g \kappa) = 
    \D_{P_{((k-1)c,c)}}^s(\diag(a,b))
    \omega_\tau(\det b)^{-1}
    f_{s,\omega_\tau;k,c}^\circ(g).
\end{align}
Since $I_{((k-1)c,c)}(s;\tau)^{K_{kc}}$ is one-dimensional, we have $f^\circ_{s,\omega_\tau;k,c}(g) = F_{k,c}(g,s,\omega_\tau)/F_{k,c}(e,s,\omega_\tau)$. Consequently, we deduce that
\begin{align}
\label{eqn: normalised Godement section}
    f_{s,\omega_\tau;k,c}^\circ(g)=  
    \frac{\nu(g)^{cs}}{
    \prod_{j=0}^{c-1}
    L(kcs-j, \omega_\tau)
    }
    \int_{G_{c}}
    \e(h E(c,ck) g)
    \nu(h)^{cks}
    \omega_\tau(\det h)\, dh.
\end{align}
As a direct consequence of Theorem \ref{thm: main thm}, we obtain the following corollary.
\begin{cor}
    \label{cor: spherical section Whittaker formula}
    Let $k\geq2$ and $c\geq1$, and recall that $S_{k,c} = \GL_c^\Delta(F) N_{(c^k)}$. For $g \in G_{kc}$ and  $\operatorname{Re}(s)\gg0$,
    \begin{align*}
        W_{k,c}^\circ(g)
        f_{s,\omega_\tau;k,c}^\circ(g) = 
        (
        \prod_{j=0}^{c-1}
    L(kcs-j, \omega_\tau)
       )^{-1}
        \int_{S_{k,c}}
        b_{\tau, c s - (c-1)/2,kc}(yg)
        \Psi_{k,c}(y)^{-1}\, dy.
    \end{align*}
\end{cor}
\begin{proof}
    Let $\operatorname{Re}(s)\gg0$. 
    From \eqref{eqn: normalised Godement section}, it suffices to show that 
    \begin{align}
    \label{eqn: unnormalised Godement (k,c)}
        W_{k,c}^\circ(g) F_{k,c}(g,s,\omega_\tau)
        =
        \int_{S_{k,c}}
        b_{\tau, c s - (c-1)/2,kc}(yg)
        \Psi_{k,c}(y)^{-1}\, dy.
    \end{align}
    Indeed, by Theorem \ref{thm: main thm} we have
    \begin{align*}
        \int_{N_{(c^k)}}
        b_{\tau, cs-(c-1)/2,kc}
        (u \diag(h,\dots, h) g) 
        \psi_{k,c}(u)^{-1}\, du 
    \end{align*}
    evaluating to 
    \begin{align*}
        \e(h E(c, kc) g)
        \nu(\diag(h,\dots, h) g)^{cs}
        &W_{k,c}^\circ(\diag(h,\dots, h) g)\\
        =&
        W_{k,c}^\circ(g) 
        \nu(g)^{cs}
        \e(h E(c, kc) g)
        \nu(h)^{kcs}
        \omega_\tau(\det h).
    \end{align*}
    Integrating over $h \in G_{c}$ and using the definition of $F_{k,c}(g,s,\omega_\tau)$ in \eqref{eqn: unnormalised Godement section}, we obtain \eqref{eqn: unnormalised Godement (k,c)} and hence the desired identity in the Corollary. This concludes the proof.
\end{proof}

\section{Proof of the main theorem}
\label{sec: Proof of main theorem}
We will prove Theorem \ref{thm: main thm} via an inductive argument. To start, we need some auxiliary results. For $k\geq2$, we define $\tau' = \Ind_{B_{k-1}}^{G_{k-1}}
(\chi_2 \otimes \cdots \otimes \chi_k)$ as an irreducible unramified principal series of $G_{k-1}$, 
and its corresponding unramified irreducible Speh representation on $G_{(k-1)c}$ given by
\begin{align*}
    \Delta(\tau', c) = \Ind_{P_{(c^{k-1})}}^{G_{(k-1)c}} 
    ((\chi_2 \circ \det) \otimes \cdots \otimes (\chi_k\circ \det)).
\end{align*}
For $h \in G_{(k-1)c}$ and $g \in G_{kc}$ we define the auxiliary function $H(h,g)$ as
\begin{align}
    \label{eqn: H(h,g)}
    H(h,g):= 
    \int_{\Mat_{(k-1)c, c}(F)}
    \e(h\begin{pmatrix}
        I_{(k-1)c} & X
    \end{pmatrix} g)
    \psi(-\tr(E(c, (k-1) c) X))\, dX.
\end{align}
We have a closed formula for $H(h,g)$ with respect to the $P_{((k-1)c,c)}$-Iwasawa decomposition of $g$.
\begin{lem}
    \label{lem: H(h,g) closed formula}
    Let $h \in G_{(k-1)c}$ and $g = \LL( \begin{smallmatrix}
        I_{(k-1)c} & Y\\ & I_c 
    \end{smallmatrix} \RR)\diag(a,b) \kappa$ for $a \in G_{(k-1)c}, b\in G_c$ and $\kappa \in K_{kc}$. Then,
    \begin{align*}
        H(h,g) = 
        \psi(\tr(E(c,(k-1)c)Y))
        \e(ha)
        \e(b^{-1}E(c,(k-1)c)h^{-1})
        \nu(h)^{-c}
        \nu(b)^{-(k-1)c}.
    \end{align*}
\end{lem}
\begin{proof}
    For such $h,g$ we observe that $h \begin{pmatrix}
        I_{(k-1)c} & X
    \end{pmatrix}g = \begin{pmatrix}
        h a & h(X+Y)b
    \end{pmatrix}\kappa$. Consequently, 
    \begin{align*}
        &H(h,g) 
        = 
        \e(ha)
        \int_{\Mat_{(k-1)c,c}(F)}
        \e(h(X+Y)b)
        \psi(-\tr(E(c,(k-1)c)X))\, dX\\
        =&
        \e(ha)
        \nu(h)^{-c}
        \nu(b)^{-(k-1)c}
        \psi(\tr(E(c,(k-1)c)Y))
        \int_{\Mat_{(k-1)c,c}(\OO)}
        \psi(-\tr(b^{-1}E(c,(k-1)c)h^{-1}X))\, dX,
    \end{align*}
    where the second equality follows from a suitable change of variables.
    By an argument similar to that in \cite[p. 99]{BFG}, we obtain the desired identity. This concludes the proof.
\end{proof}

Setting $W_{k-1,c}^{\prime\circ} \in \mathcal W( \Delta(\tau', c)^{K_{(k-1)c}}, \psi_{k-1,c})$ as the normalised spherical $(k-1, c)$-function so that $W_{k-1,c}^{\prime\circ}(e)=1$, we have the inductive integral representation of $W_{k,c}^\circ$ in terms of $W_{k-1,c}^{\prime\circ}$ and $H(h,g)$. The following lemma is a generalisation of Humphries' propagation formula \cite[Lemma 4.1]{Humphries}.
\begin{lem}
\label{lem: Whittaker}
    Let $k\geq2$. The following identity holds.
    \begin{align}
    \label{eqn: Whittaker recursive}
        W_{k,c}^\circ(g) =
        \nu(g)^{(k-1)c/2}
        \chi_1(\det g)
        \int_{G_{(k-1)c}}
        W_{k-1,c}^{\prime\circ}(h^{-1})
        \nu(h)^{kc/2}
        \chi_1(\det h)
        H(h,g)\, dh,
    \end{align}
    where we use the convention $W_{1,c}^\circ(g)= \chi_1(\det g)$ and $W_{1,c}^{\prime\circ}(g) = \chi_2(\det g)$.
\end{lem}
\begin{proof}
    Let $\chi_i = \nu^{z_i}$ for $z_i \in \C$.
    Observe that both sides of the identity \eqref{eqn: Whittaker recursive} are holomorphic functions in $z_1,\dots z_k$. Therefore, it is enough to prove the identity when $\operatorname{Re}(z_i - z_{i+1}) \gg0$ for all $1 \leq i < k$, where the integrals involved are absolutely convergent and the interchanges of integration are justified. The resulting identities can thus be extended via a standard analytic continuation argument in the inducing parameters as in \cite[Section 3]{CFGK}.
    Let $f^\circ \in (\Delta(\tau,c))^{K_{kc}}$ and $f'^\circ \in (\Delta(\tau',c))^{K_{(k-1)c}}$ be the normalised spherical functions such that $f^\circ(e) = f'^\circ(e)= 1$. We have the following integral representation for $f^\circ$ in terms of $f'^\circ$ given by
    \begin{align}
    \label{eqn: inductive spherical vector}
        f^\circ(g) =
        C(g;\chi)
        \int_{G_{(k-1)c}}
        \e(hE((k-1)c,kc)g)
        f'^\circ(h^{-1})
        \nu(h)^{kc/2}
        \chi_1(\det h)\, dh.
    \end{align}
    Here, the integral converges by the assumption that $\operatorname{Re}(z_i - z_{i+1}) \gg0$, and
\begin{align*}
    C(g;\chi) =\nu(g)^{(k-1)c/2}\chi_1(\det g) (\prod_{j=2}^k \prod_{r=1}^c L(r, \chi_1 \chi_j^{-1}))^{-1}.
\end{align*}
    Indeed, when $c=1$ the above identity is that in \cite[Equation (4.6)]{Humphries}  (up to normalisation).
    In general, let $g \in G_{kc}$ and $h \in G_{(k-1)c}$ and let $I(g)$ denote the integral on the right hand side of \eqref{eqn: inductive spherical vector}. By the $P_{(c^k)}$-Iwasawa decomposition of $G_{kc}$ we can write $g = \LL( \begin{smallmatrix}
        a &\ast \\ & b
    \end{smallmatrix}\RR) \kappa$ for $a \in G_c, b \in P_{(c^{k-1})}, \kappa \in K_{kc}$ so that $\e(
    h E((k-1)c, kc) g) = \e(hb)$. Then by performing the change of variable $h \mapsto hb^{-1}$ we have $I(g)$ evaluating to $\nu(b)^{-kc/2} \chi_1(\det b)^{-1} f'^\circ(b)  I(e)$.
    Multiplying both sides by $\nu(g)^{(k-1)c/2}\chi_1(\det g)$ we obtain
    \begin{align}
    \label{eqn: inductive spherical vector II}
        \nu(g)^{(k-1)c/2}\chi_1(\det g) I(g) 
        = f^\circ(g) I(e),
    \end{align}
    following the quasi-invariance of $f^\circ$. Since $I(e) = \prod_{j=2}^k \prod_{r=1}^c L(r, \chi_1 \chi_j^{-1})$ via a direct computation, then substituting this identity into \eqref{eqn: inductive spherical vector II} we obtain \eqref{eqn: inductive spherical vector}. 
    Next, we consider the following block Jacquet integrals
    \begin{align*}
        J_{\tau;k,c}(g) =& 
        \int_{N_{(c^k)}}
        f^\circ(
        \operatorname{antidiag}(I_{c},\dots, I_{c})
        u g)
        \psi_{k,c}(u)^{-1}\, du,&& g \in G_{kc},\\
        J_{\tau';k-1,c}(h) =& 
        \int_{N_{(c^{k-1})}}
        f'^\circ(
        \operatorname{antidiag}(I_{c},\dots, I_{c})
        u' h)
        \psi_{k-1,c}(u')^{-1}\, du', && h \in G_{(k-1)c}.
    \end{align*}
    Note that the Jacquet integrals converge when $\operatorname{Re}(z_i - z_{i+1}) \gg0$, and by multiplicity one of $(k,c)$-models, $W_{k,c}^\circ(g) =J_{\tau; k, c}(g)/J_{\tau;k, c}(e)$ and $W_{k-1,c}^{\prime\circ}(h) = J_{\tau'; k-1,c}(h)/J_{\tau';k-1,c}(e)$.
    Thus applying the integral representation of $f^\circ$ in \eqref{eqn: inductive spherical vector} into $J_{\tau; k, c}$, we have $J_{\tau; k, c}$ evaluating to
    \begin{align*}
        C(g;\chi)
        \int_{N_{(c^k)}}
        \int_{G_{(k-1)c}}
        \e(h E((k-1)c, kc) 
        \operatorname{antidiag}(I_{c},\dots, I_{c})
        u g)
        f'^\circ(h^{-1})
        \nu(h)^{kc/2}
        \chi_1(\det h)\psi_{k,c}(u)^{-1}\, dh \, du,
    \end{align*}
    For $u \in N_{(c^k)}$, we consider the factorisation
    $u = \LL(\begin{smallmatrix}
        u' & \\ & I_c 
    \end{smallmatrix}\RR) \LL( \begin{smallmatrix}
        I_{(k-1)c} & X\\ & I_c
    \end{smallmatrix} \RR)$ for $u' \in N_{(c^{k-1})}$ and $X \in \Mat_{(k-1)c,c}(F)$. Then
    \begin{align}
    \label{eqn: psi-decomposition}
        &\psi_{k,c}(u)^{-1} =
        \psi_{k-1,c}(u')^{-1}
        \psi(-\tr(E(c,(k-1)c)X)),\\
        &E((k-1)c, kc) \operatorname{antidiag}(I_{c},\dots, I_{c}) u
        =
        \operatorname{antidiag}(I_{c},\dots, I_{c}) u' \begin{pmatrix}
            I_{(k-1)c} & X
        \end{pmatrix}.
    \end{align}
    Thus, making the substitution $h' = h \cdot \operatorname{antidiag}(I_{c},\dots, I_{c}) u'$  in the integral above, we have $J_{\tau;k,c}(g)$ evaluating to
    \begin{align*}
        C(g;\chi)
        \int_{G_{(k-1)c}}
        \LL(\int_{N_{(c^{k-1})}}
        f'^\circ(
        \operatorname{antidiag}(I_{c},\dots, I_{c})
        u' h'^{-1})
        \psi_{k-1,c}(u')^{-1}\, du'
        \RR)
        \nu(h')^{kc/2}
        \chi_1(\det h')
        H(h',g)\, dh'.
    \end{align*}
    Using the identity $J_{\tau';k-1,c}(h^{-1}) = J_{\tau';k-1,c}(e) W_{k-1,c}^{\prime\circ}(h^{-1})$, the above expression becomes
    \begin{align}
    \label{eqn: Jacquet integral intermediate II}
        J_{\tau;k,c}(g) =
        J_{\tau';k-1,c}(e) 
        C(g;\chi)
        \int_{G_{(k-1)c}}
        W_{k-1,c}^{\prime\circ}(h^{-1})
        \nu(h)^{kc/2}
        \chi_1(\det h) 
        H(h,g)\, dh.
    \end{align}
    Thus, to obtain \eqref{eqn: Whittaker recursive} it suffices to check for $g = e$.
    From Lemma \ref{lem: H(h,g) closed formula} we have
    \begin{equation}
    \label{eqn: H(h,e)}
        \begin{aligned}
             H(h,e)
        =
        \e(h) \nu(h)^{-c}
        \e(E(c, (k-1)c) h^{-1}),
        \end{aligned}
    \end{equation}
    and using this identity, we get
    \begin{align}
        \label{eqn: support condition I}
        W_{k-1,c}^{\prime\circ}(h^{-1})
        \nu(h)^{kc/2}
        \chi_1(\det h) 
        H(h,e) = 1_{K_{(k-1)c}}(h).
    \end{align}
Indeed suppose $W_{k-1,c}^{\prime\circ}(h^{-1}) H(h,e) \neq 0$. Using the block Iwasawa decomposition of $h \in G_{(k-1)c}$, we can write
$h = \kappa \diag(a_1,\dots, a_{k-1}) u'$ for $\kappa \in K_{(k-1)c}, a_i \in G_c, u' \in N_{(c^{k-1})}$. Then by identity \eqref{eqn: H(h,e)}, both $h$ and $E(c, (k-1) c)h^{-1}$ have integral entries for $H(h,e) \neq 0$. Therefore, $a_i$ and $a_{k-1}^{-1}$ are all integral. Also, by the quasi-invariance of $W_{k-1,c}^{\prime\circ}$ we get
    \begin{align*}
        W_{k-1,c}^{\prime\circ}(h^{-1}) = 
        \psi_{k-1,c}(u')^{-1}
        W_{k-1,c}^{\prime\circ}(\diag(a_1^{-1},\dots, a_{k-1}^{-1})).
    \end{align*}
    By a standard argument similar to \cite[p. 99]{BFG}, the non-vanishing of $W_{k-1,c}^{\prime\circ}(h^{-1})$ implies that $a_{i+1}a_i^{-1}\in \Mat_{c}(\OO)$ for $1 \leq i \leq k-2$. Since $a_{k-1}^{-1} \in \Mat_c(\OO)$, Using the identity $a_i^{-1} = a_{i+1}^{-1}(a_{i+1}a_i^{-1})\, 1 \leq i \leq k-2$, we deduce that $a_i^{-1} \in \Mat_c(\OO)$ for all $1 \leq i \leq k-1$. As each $a_i \in \Mat_c(\OO)$, we conclude that $a_i \in K_c$ for all $i$. It follows that $\det h \in \OO^\tm$. Since $h$ is integral we obtain $h \in K_{(k-1)c}$. 
    
    Conversely, if $h \in K_{(k-1)c}$ then 
    $W_{k-1,c}^{\prime\circ}(h^{-1})
        \nu(h)^{kc/2}
        \chi_1(\det h) 
        H(h,e) = 1$ since $\chi_1$ is unramified. Thus, we obtain the support condition \eqref{eqn: support condition I}. Consequently,
    \begin{align*}
        \int_{G_{(k-1)c}}
        W_{k-1,c}^{\prime\circ}(h^{-1})
        \nu(h)^{kc/2}
        \chi_1(\det h) 
        H(h,e) \, dh 
        =
        \int_{K_{(k-1)c}}\, dk = 1.
    \end{align*}
    Therefore, setting $g=e$ into the integral representation for $J_{\tau;k,c}(g)$ in \eqref{eqn: Jacquet integral intermediate II},  we obtain $ J_{\tau;k,c}(e) = J_{\tau';k-1,c}(e) 
        \prod_{j=2}^k \prod_{r=1}^{c} L(r, \chi_1 \chi_j^{-1})^{-1}$.
    Hence, using the identity $W_{k,c}^\circ(g) = J_{\tau;k,c}(g)/J_{\tau;k,c}(e)$ we obtain the desired identity \eqref{eqn: Whittaker recursive}. This concludes the proof.
\end{proof}
Next, we have a  similar identity for the generating functions $\Delta_{\chi,s,kc}$.
\begin{lem}
    \label{lem: generating function lemma}
    Let $a \in G_{(k-1)c}$ and $b \in G_c$.
    For $1 \leq r < k$ and unramified characters $\chi_i: F^\tm \to \C^\tm$, we have
    \begin{equation}
    \label{eqn: Induction GF}
        \begin{aligned}
            \int_{N_{(c^k)}}
            &(\Delta_{\chi_1,s,kc} \ast \cdots \ast \Delta_{\chi_r, s, kc})(u \diag(a,b))
            \psi_{k,c}(u)^{-1}\, du\\
            =&
            1_{K_{c}}(b)
            \int_{N_{(c^{k-1})}}
            (\Delta_{\chi_1,s+c/2,(k-1)c} \ast \cdots \ast \Delta_{\chi_r, s+c/2, (k-1)c})
            (u'a)
            \psi_{k-1,c}(u')^{-1}\, du'.
        \end{aligned}
    \end{equation}
\end{lem}
\begin{proof}
    We will proceed via induction on $r$. For $r=1$, we consider the decomposition of $u \in N_{(c^k)}$ as that in the proof of the previous lemma so that $\e(u \diag(a,b)) = \e(u' a) \e(u' X b) \e(b)$ and $\psi_{k,c}(u)^{-1}$ has the same decomposition as that in \eqref{eqn: psi-decomposition}. With these, the left hand side of \eqref{eqn: Induction GF} becomes
    \begin{align*}
        1_{K_{c}}(b) 
        \nu(a)^{s+(kc-1)/2}
        \chi_1(\det a) 
        \int_{N_{(c^{k-1})}}
        \e(u' a) 
        \psi_{k-1,c}(u')^{-1}\, du'.
    \end{align*}
    By definition of $\Delta_{\chi_1, s+c/2, (k-1)c}(u'a) = \e(u'a) \nu(a)^{s+(kc-1)/2} \chi_1(\det a)$, the expression above is precisely that of the right hand side of \eqref{eqn: Induction GF}. Thus, we have the identity \eqref{eqn: Induction GF} for $r=1$.
    
    Assume by the induction hypothesis that \eqref{eqn: Induction GF} holds for $r-1$ factors. For the following calculation, let $2 \leq r \leq k$ and fix $g \in G_{kc}$.  Expanding the convolution, we obtain 
    \begin{equation*}
        \begin{aligned}
            \int_{G_{kc}}
            \Delta_{\chi_r,s,kc}(x^{-1}g)
            \LL[
            \int_{N_{(c^k)}}
            (\Delta_{\chi_1,s,kc} \ast \cdots \ast \Delta_{\chi_{r-1},s,kc})(ux) 
            \psi_{k,c}(u)^{-1}\, du 
            \RR]dx.
        \end{aligned}
    \end{equation*}
    By the Iwasawa decomposition, we can write $x = \LL( \begin{smallmatrix}
        I_{(k-1)c} & X \\ & I_c
    \end{smallmatrix}\RR) \diag(h,t) \kappa$ for  $h \in G_{(k-1)c}, t \in G_{c}, \kappa \in K_{kc}$.
    For a convolution of $r$ factors, write
    \begin{align}
   \label{eqn: L-integral representation}
       L(x,k,c,s;\chi_1,\dots, \chi_r):= \int_{N_{(c^k)}}
(\Delta_{\chi_1,s,kc}*\cdots*\Delta_{\chi_r,s,kc})(ux)
\psi_{k,c}(u)^{-1}\,du.
   \end{align}
   Applying the induction hypothesis to the inner integral with $r-1$ factors gives
   \begin{align*}
    L(x,k,c,s;\chi_1,\dots,\chi_{r-1})
    &= \psi(\tr(E(c,(k-1)c)X))\,1_{K_c}(t)
     L(h,k-1,c,s+c/2;\chi_1,\dots,\chi_{r-1}).
\end{align*}
   Let $g \in G_{kc}$ as $\e(x^{-1}g) = \e(h^{-1} \begin{pmatrix}
        I_{(k-1)c} & -X
   \end{pmatrix}  g) \e(t^{-1} E(c,kc) g)$ and for $t \in K_{c}$ we have $\e(t^{-1} E(c, kc) g) = \e(E(c, kc)g)$ then  
   $L(g,k,c,s;\chi_1,\dots,\chi_r)$ can be reduced to
  \begin{equation}
  \label{eqn: L(g,k,c) Intermediate II}
      \begin{aligned}
          \nu(g)^{s+(kc-1)/2}&\chi_r(\det g) \e(E(c,kc)g)
\int_{G_{(k-1)c}}
\nu(h)^{-s-(kc-1)/2-c}
\chi_r(\det h)^{-1}H(h^{-1},g)\\
&\tm
\left[
\int_{N_{(c^{k-1})}}
(\Delta_{\chi_1,s+c/2,(k-1)c}*\cdots*
 \Delta_{\chi_{r-1},s+c/2,(k-1)c})(u'h)
\psi_{k-1,c}(u')^{-1}\,du'
\right]dh.
      \end{aligned}
  \end{equation}
We now restrict to the case $r < k$ and set $g =\diag(a,b)$ where $a \in G_{(k-1)c}$ and $b \in G_c$. Consider the inner integral in \eqref{eqn: L(g,k,c) Intermediate II}, given by
\begin{align*}
    L(h, k-1, c, s + c/2;\chi_1,\dots, \chi_{r-1}).
\end{align*}
By the Iwasawa decomposition for $h \in G_{(k-1)c}$, we can write 
$ h = \begin{pmatrix}
        I_{(k-2)c} & Y\\ & I_{c}
    \end{pmatrix}\diag(a_0, t_0) \kappa_0$ for $a_0 \in G_{(k-2)c}, 
    t_0 \in G_{c},
    \kappa_0 \in K_{(k-1)c}$. We will show that if $L(h, k-1, c, s+c/2; \chi_1, \dots, \chi_{r-1}) \neq 0$ then $t_0 \in K_c$ and $\e(b) \e(b^{-1} E(c, (k-1)c) h) = 1_{K_c}(b)$.
Indeed via the integral representation in \eqref{eqn: L-integral representation},
\begin{align*}
    L(h, k-1, c, s+c/2; \chi_1, \dots, \chi_{r-1})
    =
    \psi(\tr(E(c,(k-2)c)Y))
    L(\diag(a_0, t_0), k-1, c, s+c/2;\chi_1,\dots, \chi_{r-1}),
\end{align*}
and by the induction hypothesis we have $L(\diag(a_0, t_0), k-1, c, s+c/2;\chi_1,\dots, \chi_{r-1})$ evaluating to 
\begin{align*}
    1_{K_c}(t_0)
    \int_{N_{(c^{k-2})}}
    (\Delta_{\chi_1,s+c, (k-2)c} \ast \cdots \ast \Delta_{\chi_{r-1},s+c, (k-2)c})
    (u' a_0)
    \psi_{k-2,c}(u')^{-1}\, du'.
\end{align*}
Consequently, the non-vanishing assumption implies that $t_0 \in K_c$. Moreover, as $t_0 \in K_c$ we have
\begin{align*}
    \e(b)
    \e(b^{-1} E(c,(k-1)c)h)
    = \e(b) \e(b^{-1} t_0) = \e(b) \e(b^{-1}) = 1_{K_c}(b).
\end{align*}
As a result, 
\begin{align*}
    \e(b)
    \e(b^{-1} E(c, (k-1)c) h)
    &L(h, k-1, c, s+c/2; \chi_1, \dots, \chi_{r-1})\\
    =&
    1_{K_c}(b) L(h, k-1, c, s+c/2; \chi_1, \dots, \chi_{r-1}).
\end{align*}
Moreover as
\begin{align*}
    H(h^{-1}, \diag(a,b)) =
    \e(h^{-1}a) 
    \nu(h)^{c}
    \nu(b)^{-(k-1)c} 
    \e(b^{-1} E(c, (k-1)c) h)
\end{align*}
via Lemma \ref{lem: H(h,g) closed formula},
we have \eqref{eqn: L(g,k,c) Intermediate II} evaluating to 
\begin{align*}
    1_{K_c}(b) 
    \int_{G_{(k-1)c}}
    \e(h^{-1}a)
    \nu(h^{-1}a)^{s+(kc-1)/2}
    \chi_r(\det(h^{-1}a))
    L(h,k-1, c,s+c/2;\chi_1,\dots, \chi_{r-1})
    \,d h.
\end{align*}
As $\e(h^{-1}a) \nu(h^{-1}a)^{s+(kc-1)/2} \chi_r(\det(h^{-1}a)) = \Delta_{\chi_r,s+c/2,(k-1)c}(h^{-1}a)$, the above expression becomes the right hand side of \eqref{eqn: Induction GF}. This concludes the proof.
\end{proof}
With these, we can proceed with the proof of Theorem \ref{thm: main thm}. Similar to the previous lemma, we will induct on $k$.  For $k=1$, the unipotent group is trivial and $E(c, c) = I_{c}, W_{1,c}^\circ(g) = \chi_1(\det g)$ so Theorem \ref{thm: main thm} holds trivially. Suppose the theorem holds for $k-1$, we write
\begin{align*}
    b_{\tau,s,kc} = \Delta_{\chi_2,s, kc} \ast \cdots \ast \Delta_{\chi_k,s, kc} \ast \Delta_{\chi_1, s, kc}.
\end{align*}
Then, from \eqref{eqn: L(g,k,c) Intermediate II} we have
\begin{align*}
    \int_{N_{(c^k)}}&b_{\tau,s,kc}(ug)\psi_{k,c}(u)^{-1}\,du =
        \e(E(c,kc)g)
\nu(g)^{s+(kc-1)/2}\chi_1(\det g)\\
\cdot&
\int_{G_{(k-1)c}}
\nu(h)^{-s-(kc-1)/2-c}
\chi_1(\det h)^{-1}H(h^{-1},g)
\left[
\int_{N_{(c^{k-1})}}
b_{\tau',\,s+c/2,(k-1)c}(u'h)
\psi_{k-1,c}(u')^{-1}\,du'
\right]dh,
\end{align*}
where
\begin{align*}
    b_{\tau',s+c/2,(k-1)c} = 
    \Delta_{\chi_2, s+c/2,(k-1)c} \ast \cdots \ast \Delta_{\chi_k, s+c/2,(k-1)c}
\end{align*}
Then, applying the induction hypothesis to the inner integral we have
\begin{align*}
    \int_{N_{(c^{k-1})}}
b_{\tau',\,s+c/2,(k-1)c}(u'h)
\psi_{k-1,c}(u')^{-1}\,du'
=&
\e(E(c, (k-1)c) h) 
\nu(h)^{s+c-1/2} W_{k-1,c}^{\prime\circ}(h).
\end{align*}
Consequently, $\int_{N_{(c^k)}}b_{\tau,s,kc}(ug)\psi_{k,c}(u)^{-1}\,du$ evaluates to 
\begin{align*}
    \e(E(c,kc)g)
\nu(g)^{s+(kc-1)/2}\chi_1(\det g)
\int_{G_{(k-1)c}}
W_{k-1,c}^{\prime\circ}(h^{-1})
\nu(h)^{kc/2}
\chi_1(\det h) 
\e(E(c, (k-1)c)h^{-1}) H(h,g)\, dh.
\end{align*}
Also by Lemma \ref{lem: H(h,g) closed formula}
\begin{align*}
    \e(E(c,kc)g)\,
\e(E(c,(k-1)c)h^{-1})
H(h,g)
=
\e(E(c,kc)g)H(h,g).
\end{align*}
We can thus omit the factor $\e(E(c, (k-1)c)h^{-1})$ from the integrand. Applying the integral representation of $W_{k,c}^\circ$ in terms of $W_{k-1,c}^{\prime\circ}$ from Lemma \ref{lem: Whittaker} yields the desired identity and completes the proof of Theorem \ref{thm: main thm}.

\section{Applications}
\label{sec: Applications}
In this section, we will provide some applications of the generating function representation of $W_{k,c}^\circ$ regarding the computation of some unramified local integrals. Throughout this section, we will let $\mathbf{k}$ denote a number field and $\A$ denote its ring of adeles.

\subsection{Ginzburg-Rallis type integrals}
\label{sec: Ginzburg-Rallis type integrals}
In \cite[Section 5]{GinzburgEulerian} and \cite[Section 6.1]{MWZ}, the authors have suggested the following global integrals $I(\varphi, \theta_{\tau_3}, f_{s,\omega_{\tau_3};3,2})$ and $I(\varphi, \theta_{\tau_2},s)$ respectively. Let $\pi$, $\tau_2$ and $\tau_3$ be cuspidal representations of $\PGL_6(\A)$ and $\GL_2(\A)$ and $\GL_3(\A)$ respectively. Let $\Delta(\tau_2, 2)$ and $\Delta(\tau_3, 2)$ be the corresponding Speh representation of $\GL_4(\A)$ and $\GL_6(\A)$ respectively. Given $s \in \C$, we define the character $\chi_{s,\tau_2}: \GL_4(\A) \tm \GL_2(\A) \to \C^\tm$ by $\chi_{s,\tau_2}(g_1,g_2) = \omega_{\tau_2}(\det g_2)^{-1} |\det g_1|^s\cdot |\det g_2|^{-2s}$ for $(g_1,g_2) \in \GL_4(\A) \tm \GL_2(\A)$. Also, we define the unnormalised induced representation $ I_{(4,2)}(s;\tau_3) = \Ind_{P_{(4,2)}(\A)}^{\GL_6(\A)} \D_{P_{(4,2)}}^{s}(\mathbf 1 \otimes \omega_{\tau_3}^{-1})$. Given $f_{s,\omega_{\tau_3};3,2} \in I_{(4,2)}(s;\tau_3)$, define the corresponding Eisenstein series as
\begin{align*}
    E(g, f_{s,\omega_{\tau_3};3,2}) = \sum_{\gamma \in P_{(4,2)}(\mathbf k) \sm \GL_6(\mathbf k)}
    f_{s,\omega_{\tau_3};3,2}(\gamma g), && g \in \GL_6(\A).
\end{align*}
Given $\varphi \in \pi$, $\theta_{\tau_3} \in \Delta(\tau_3, 2)$ and $\theta_{\tau_2} \in \Delta(\tau_2, 2)$,  we define the global integrals as
\begin{align*}
    I(\varphi, \theta_{\tau_3}, f_{s,\omega_{\tau_3};3,2})
    =& 
    \int_{Z(\A) \GL_6(\mathbf k) \sm \GL_6(\A)}
    \varphi(g)
    \theta_{\tau_3}(g)
    E(g, f_{s,\omega_{\tau_3};3,2}) \,dg,\\
    I(\varphi, \theta_{\tau_2},s) 
    =&
    \int_{Z^\Delta(\A)(\GL_4(\mathbf k) \tm \GL_2(\mathbf k)) \sm (\GL_4(\A) \tm \GL_2(\A))}
    \chi_{s,\tau_2}(g_1,g_2)
    \varphi(\diag(g_1,g_2))
    \theta_{\tau_2}(g_1)\,dg_1\, dg_2,
\end{align*}
where $Z^\Delta = \{(tI_4, tI_2): t \in \GL_1\} \subset \GL_4 \tm \GL_2$.
By the uniqueness result of \cite{JSZ, JLX}, the above global integrals are Eulerian.  More specifically, we have the following theorem.
\begin{thm}
    \label{thm: Ginzburg-Rallis unfolding}
    (\cite{GinzburgEulerian} and \cite[Lemma 6.1]{MWZ}) The integrals $I(\varphi, \theta_{\tau_3}, f_{s,\omega_{\tau_3};3,2})$ and $I(\varphi, \theta_{\tau_2},s)$ defined above are absolutely convergent away from the poles of its Eisenstein series. More specifically, assuming that $\pi$ admits a non-zero Ginzburg-Rallis model then for $\operatorname{Re}(s)\gg0$, both integrals are Eulerian and unfold to 
    \begin{align*}
         I(\varphi, \theta_{\tau_3}, f_{s,\omega_{\tau_3};3,2})=& 
        \int_{\GL_2^\Delta(\A) N_{(2^3)}(\A) \sm \GL_6(\A)}
         H_{\varphi}^{GR}(g)
        W_{3,2}(\theta_{\tau_3};g)
        f_{s,\omega_{\tau_3};3,2}(g) \, dg,\\
        I(\varphi, \theta_{\tau_2},s) =&
        \int_{\GL_2^\Delta(\A) \Mat_2(\A) \sm (\GL_4(\A) \tm \GL_2(\A))}
        \chi_{s,{\tau_2}}(g_1,g_2)
        H_{\varphi}^{GR}(\diag(g_1,g_2))
        W_{2,2}(\theta_{\tau_2};g_1)\, dg_1\, dg_2,
    \end{align*}
    where 
    \begin{align*}
         H_{\varphi}^{GR}(g)=& 
        \int_{Z(\A) \GL_2(\mathbf k) \sm \GL_2(\A)}
        \int_{N_{(2^3)}(\mathbf k) \sm N_{(2^3)}(\A)}
        \varphi(u \diag(h,h,h)g)
        \psi_{3,2}(u)\, du \, dh,
    \end{align*}
    and
    \begin{align*}
        W_{3,2}(\theta_{\tau_3};g)=&
        \int_{N_{(2^3)}(\mathbf k) \sm N_{(2^3)}(\A)}
        \theta_{\tau_3}(v g)
        \psi_{3,2}(v)^{-1}\, dv, && 
        W_{2,2}(\theta_{\tau_2};h)=&
        \int_{N_{(2^2)}(\mathbf k) \sm N_{(2^2)}(\A)}
        \theta_{\tau_2}(u h)
        \psi_{2,2}(u)^{-1}\, du,
    \end{align*}
    such that  $\GL_2^\Delta \cong \GL_2$ is realised as a subgroup of $\GL_6$ and $\GL_4 \tm \GL_2$ via $\{\diag(h,h,h): h \in \GL_2\} \subset \GL_6$ and $\{(\diag(h,h), h):h \in \GL_2\} \subset \GL_4 \tm \GL_2$ respectively, also $\Mat_2$ is realised as a subgroup of $\GL_4 \tm \GL_2$ via $\LL\{(\LL( \begin{smallmatrix}
        I_2 & X\\ & I_2
    \end{smallmatrix} \RR), I_2): X \in \Mat_2\RR\}$.
\end{thm}
In the local unramified setting, let $\pi$ be an irreducible unramified representation of $G_6$ with trivial central character and let $x_0 \in \pi^{K_6}$ to be the normalised spherical vector in $\pi$. Let $H \in \operatorname{Hom}_{S_{3,2}}(\pi, \Psi_{3,2}^{-1})$ be a nonzero linear functional such that the function $g \mapsto H(\pi(g)x_0)$ is of moderate growth. Then
\begin{align*}
    H(\pi(u \diag(h,h,h) g \kappa) x_0) = \psi_{3,2}(u)^{-1}H(\pi(g) x_0),
\end{align*}
for all $u \in N_{(2^3)}, h \in G_2, g \in G_6$ and $\kappa \in K_6$.
Recalling the notation used in earlier sections, we can consider the corresponding unramified local integrals $\calZ(H(x_0), W_{3,2}^\circ, f_{s,\omega_{\tau_3};3,2}^\circ)$ and $\calZ(H(x_0), W_{2,2}^\circ, s)$ given by
\begin{align*}
    \calZ(H(x_0), W_{3,2}^\circ, f_{s,\omega_{\tau_3};3,2}^\circ) =&
    \int_{G_2^\Delta(F) N_{(2^3)} \sm G_6}
    H(\pi(g) x_0)
    W_{3,2}^\circ(g)
    f_{s,\omega_{\tau_3};3,2}^\circ(g)\, dg, \\
    \calZ(H(x_0), W_{2,2}^\circ, s) =&
    \int_{G_2^\Delta(F)\Mat_2(F)\sm (G_4 \tm G_2)}
    \chi_{s,\tau_2}(g_1,g_2)
    H(\pi(\diag(g_1,g_2))x_0)
    W_{2,2}^\circ(g_1)\, dg_1\,dg_2.
\end{align*}
As a direct consequence of Theorem \ref{thm: main thm} and Corollary \ref{cor: spherical section Whittaker formula}, we have the following proposition.
\begin{prop}
    Assuming that $\operatorname{Re}(s)\gg0$, the unramified local integrals defined above evaluate to
    \begin{align*}
        \calZ(H(x_0), W_{3,2}^\circ, f_{s,\omega_{\tau_3};3,2}^\circ)
        =&
        \frac{
        L\LL(2s-1/2, \pi \tm \tau_3\RR)
        }{
        L(6s-1, \omega_{\tau_3}) L(6s,\omega_{\tau_3})
        } H(x_0),\\
        \calZ(H(x_0), W_{2,2}^\circ, s) =&
        L(s+1/2, \pi \tm \tau_2) H(x_0).
    \end{align*}
\end{prop}
\begin{proof}
We will only provide details of the evaluation of $\calZ(H(x_0), W_{3,2}^\circ, f_{s,\omega_{\tau_3};3,2}^\circ)$ as a similar (and simpler) argument follows for the evaluation of $\calZ(H(x_0), W_{2,2}^\circ, s)$.
The proof follows that in \cite{BFG}. Let $\operatorname{Re}(s)\gg0$ and suppose that $\tau_3 = \Ind_{B_3}^{G_3}(\chi_1 \otimes \chi_2 \otimes \chi_3)$ is an irreducible unramified principal series of $G_3$. Assume further that $\Delta(\tau_3,2)$ is an irreducible unramified representation of $G_6$ satisfying $\Delta(\tau_3, 2) \cong 
    \Ind_{P_{(2^3)}}^{G_6}
    ((\chi_1 \circ \det) \otimes (\chi_2 \circ \det) \otimes (\chi_3 \circ \det))$. 
    Then setting 
    \begin{align*}
        b_{\tau_3,2s-1/2,6} = \Delta_{\chi_1,2s-1/2,6} \ast \Delta_{\chi_2,2s-1/2,6} \ast \Delta_{\chi_3,2s-1/2,6},
    \end{align*}
    we have
\begin{align*}
    L(2s-1/2, \pi \tm \tau_3)H(x_0) 
    =&
    \int_{G_6} b_{\tau_3,2s-1/2,6}(g) (\sigma_\pi(g) H(x_0))\, dg
    =
    \int_{G_6} b_{\tau_3,2s-1/2,6}(g) H(\pi(g) x_0)\, dg,
\end{align*}
from Proposition \ref{prop: GF L(s,pi x tau)} and \cite[Proposition 2.1]{BFG}.
Moreover since $S_{3,2} = \GL_{2}^\Delta(F) N_{(2^3)}$ is unimodular,
\begin{align}
\label{eqn: Ginzburg-Rallis unramified comp I}
    \int_{G_6} b_{\tau_3,2s-1/2,6}(g) H(\pi(g) x_0)\, dg 
    =&
    \int_{S_{3,2}\sm G_6} \LL( \int_{S_{3,2}} b_{\tau_3,2s-1/2,6}(yg) \Psi_{3,2}(y)^{-1}\, dy \RR) H(\pi(g) x_0)\, dg,
\end{align}
where we have used the quasi-invariance of $H(\pi(g)x_0)$.
Applying Corollary \ref{cor: spherical section Whittaker formula} to the inner integral on the right of \eqref{eqn: Ginzburg-Rallis unramified comp I}, we obtain
\begin{align*}
    L(2s-1/2, \pi \tm \tau_3)H(x_0) 
    =
    L(6s-1,\omega_{\tau_3})
    L(6s,\omega_{\tau_3})
    \int_{S_{3,2}\sm G_6}
    W_{3,2}^\circ(g) 
    f_{s,\omega_{\tau_3};3,2}^\circ(g)
    H(\pi(g) x_0)\, dg.
\end{align*}
Since the integral above is precisely $\mathcal Z(H(x_0), W_{3,2}^\circ, f_{s,\omega_{\tau_3};3,2}^\circ)$, we can conclude the proof.
\end{proof}

\subsection{Kaplan's integral}
\label{sec: Kaplan's integral}
In this subsection, let $\tau$ and $\tau'$ be irreducible generic representations of $G_k$ and $G_{k'}$ respectively.
In a recent paper \cite{Kaplan}, Kaplan has constructed a new family of local Speh integrals.
Let $W \in \mathcal W(\Delta(\tau, c), \psi_{k,c})$ and $W' \in \mathcal W(\Delta(\tau',c), \psi_{k',c}^{-1})$.
For $k<k'$, Kaplan's local integral \cite[Equation (10.2)]{Kaplan} is defined by
\begin{align}
    \label{eqn: Kaplan's integral}
    Z(s, W, W') = \int_{N_{(c^k)} \sm G_{kc}}
    W(g) 
    W'(\diag(g, I_{(k'-k)c}))
    |\det g|^s \, dg.
\end{align}
This integral is a natural generalisation of the co-rank zero case by Lapid and Mao \cite{Lapid-Mao}.
Suppose that $k = k'$ and let $\Phi\in \mathcal S(\Mat_{c,kc}(F))$. The Lapid-Mao local Speh integral is defined by
\begin{align*}
    Z(s,W,W', \Phi) = 
    \int_{N_{(c^k)} \sm G_{kc}}
    W(g)
    W'(g)
    \Phi(\operatorname{pr}(g))
    |\det g|^s \, dg,
\end{align*}
where $\operatorname{pr}(g)$ is the $c\tm kc$ matrix formed by the last $c$ rows of $g$. We remark that the case $k' = k+1$ of \eqref{eqn: Kaplan's integral} has been studied in \cite{AKY}. We now return to the case $k < k'$ and assume that both $\tau$ and $\tau'$ are unramified principal series satisfying the hypotheses of Section \ref{sec: review}. In particular, the corresponding Speh representation $\Delta(\tau,c)$ and $\Delta(\tau',c)$ are also irreducible and unramified. We consider the unramified local integral version of \eqref{eqn: Kaplan's integral}, given by
\begin{align}
    \label{eqn: Kaplan-Integral Unramified Computation}
        Z(s,W_{k,c}^\circ, W_{k',c}^\circ) = 
        \int_{N_{(c^k)} \sm G_{kc}}
        W_{k,c}^\circ(g)
        W_{k',c}^\circ(\diag(g, I_{(k'-k)c}))
        |\det g|^{s}\, dg
    \end{align}
where we have retained the same notation as in earlier sections, with $W_{k',c}^\circ \in \mathcal W(\Delta(\tau', c), \psi_{k',c}^{-1})^{K_{k'c}}$. As a consequence of Theorem \ref{thm: main thm}, we obtain the following proposition.
\begin{prop}
    \label{prop: Kaplan's integral}
    Let $1 \leq k < k'$ and $c \geq 1$. For $\operatorname{Re}(s)\gg0$, the unramified Kaplan local integral $Z(s,W_{k,c}^\circ, W_{k',c}^\circ)$ evaluates to the product of local tensor $L$-functions:
    \begin{align*}
        Z(s,W_{k,c}^\circ, W_{k',c}^\circ) = \prod_{j=0}^{c-1}
        L\LL( s + (k'-k)c/2 - j, \tau \tm \tau' \RR).
    \end{align*}
\end{prop}
\begin{proof}
    Let $\operatorname{Re}(s)\gg0$ and suppose $\tau = \Ind_{B_k}^{G_k}(\chi_1 \otimes \cdots \otimes  \chi_k)$ and $\tau' = \Ind_{B_{k'}}^{G_{k'}}(\chi_1' \otimes \cdots \otimes \chi_{k'}')$. We have
    \begin{align*}
        \Delta(\tau, c) \cong \Ind_{P_{(c^k)}}^{G_{kc}}
        ((\chi_1 \circ \det) \otimes \cdots \otimes (\chi_k \circ \det)), && 
        \Delta(\tau',c) \cong \Ind_{P_{(c^{k'})}}^{G_{k'c}}
        ((\chi_1' \circ \det) \otimes \cdots \otimes (\chi_{k'}' \circ \det)).
    \end{align*}
    From Proposition \ref{prop: GF L(s,pi x tau)} and $W_{k',c}^\circ$ being $\Delta(\tau',c)$-spherical, we have
    \begin{equation}
    \label{eqn: Kaplan integral 0}
        \begin{aligned}
            \prod_{j=0}^{c-1} L(s + (c-1)/2 - j, \tau \tm \tau') 
        =&
        \prod_{i=1}^k L(s, \Delta(\tau',c) \otimes \chi_i)\\
        =&
        \int_{G_{k'c}}
        (\Delta_{\chi_1,s,k'c} \ast \cdots \ast \Delta_{\chi_k,s,k'c})(g)
        W_{k',c}^\circ(g)\,d g.
        \end{aligned}
    \end{equation}
    Proceeding with the $P_{(c^{k'})}$-Iwasawa decomposition, the above integral becomes
    \begin{align*}
        \int_{G_c^{k'}}
W^\circ_{k',c}\bigl(\operatorname{diag}(m_1,\ldots,m_{k'})\bigr)
\delta_{P_{(c^{k'})}}\bigl(\operatorname{diag}(m_1,\ldots,m_{k'})\bigr)^{-1}
L\bigl(\diag(m_1,\dots, m_{k'}),k',
c,s;\chi_1,\dots,\chi_k\bigr)
dm_i,
    \end{align*}
where $L$ is the unipotent integral defined by \eqref{eqn: L-integral representation}.
Moreover, given $a \in G_{kc}$ and $m_{k+1}, \dots, m_{k'} \in G_c$, we can apply Lemma \ref{lem: generating function lemma} successively $k'-k$ many times followed by Theorem \ref{thm: main thm} to obtain
\begin{align*}
L\bigl(\diag(a,m_{k+1},\dots,m_{k'}),k',c,s;\chi_1,\dots,\chi_k\bigr)
    =
    \prod_{i=k+1}^{k'} 1_{K_c}(m_i) \cdot 
            \e(E(c,kc) a)
            \nu(a)^{s+(k'-k)c/2 + (c-1)/2} W_{k,c}^\circ(a).
\end{align*}
Using this identity with $a = \diag(m_1,\dots, m_k)$, we have the integral in \eqref{eqn: Kaplan integral 0} evaluating to
    \begin{equation*}
        \begin{aligned}
            \int_{G_c^k}
&W^\circ_{k,c}\bigl(\operatorname{diag}(m_1,\ldots,m_k)\bigr)
W^\circ_{k',c}\bigl(\operatorname{diag}(m_1,\ldots,m_k,I_{(k'-k)c})\bigr)
\delta_{P_{(c^k)}}\bigl(\operatorname{diag}(m_1,\ldots,m_k)\bigr)^{-1}
\\
&\times
\e\LL(E(c,kc)\operatorname{diag}(m_1,\ldots,m_k)\RR)
\nu\bigl(\operatorname{diag}(m_1,\ldots,m_k)\bigr)^{
s-\frac{(k'-k)c}{2}+\frac{c-1}{2}}\, dm_i.
        \end{aligned}
    \end{equation*}
Furthermore from a similar argument for the proof of \eqref{eqn: support condition I}, we have the following support condition $\e(E(c,kc)g) W_{k',c}^\circ(\diag(g, I_{(k'-k)c}))
    =
    W_{k',c}^\circ(\diag(g, I_{(k'-k)c}))$ for $g \in G_{kc}$. 
Consequently,
we can simplify the above expression to obtain
\begin{equation}
\label{eqn: KaplanIntegral Final}
    \begin{aligned}
\int_{G_c^k}
&W^\circ_{k,c}\bigl(\operatorname{diag}(m_1,\ldots,m_k)\bigr)
    W^\circ_{k',c}\bigl(\operatorname{diag}(m_1,\ldots,m_k,I_{(k'-k)c})\bigr)
    \\
    \tm 
    &\delta_{P_{(c^k)}}\bigl(\operatorname{diag}(m_1,\ldots,m_k)\bigr)^{-1}
    \nu\bigl(\operatorname{diag}(m_1,\ldots,m_k)\bigr)^{
s-\frac{(k'-k)c}{2}+\frac{c-1}{2}}\, dm_i.
    \end{aligned}
\end{equation}
On the other hand, using the integral representation for $Z(s - (k'-k)c/2 + (c-1)/2, W_{k,c}^\circ, W_{k',c}^\circ)$ in \eqref{eqn: Kaplan-Integral Unramified Computation} and proceeding with the $P_{(c^k)}$-Iwasawa decomposition for $G_{kc}$ we obtain precisely \eqref{eqn: KaplanIntegral Final}.
This concludes the proof.
\end{proof}

\subsection{New-way integrals for $\GL_{(k+r)c} \tm \PGL_k$}
\label{sec: New-way integrals for General Linear Groups}
In this subsection, we will extend the construction of new-way integrals for $\GL_{rn}$ given in \cite[Section 1]{BFG} to new-way integrals for $\GL_{(k+r)c} \tm \PGL_k$ where $k,c \geq2$ and  $r\geq1$.
Let $\pi$ and $\tau$ be cuspidal representations of $\GL_{(k+r)c}(\A)$ and $\PGL_k(\A)$ respectively. Let $\Delta(\tau, c)$ be the Speh representation of $\PGL_{kc}(\A)$ associated with $\tau$. Given $\varphi \in \pi$ and $\theta_\tau \in \Delta(\tau, c)$, we will consider the following global integral $I(\varphi, \theta_\tau, s)$ given as
\begin{align*}
I(\varphi, \theta_\tau, s)=
    \int_{\GL_{kc}(\mathbf k) \sm \GL_{kc}(\A)}
    \int_{
     N_{((k+1)c, c^{r-1})}(\mathbf k) \sm  N_{((k+1)c, c^{r-1})}(\A)
    }
    \varphi(v \begin{pmatrix}
        g &\\ & I_{rc}
    \end{pmatrix})
    \psi_{k+r,c}(v) 
    \theta_\tau(g)
    \nu(g)^s\, dv\, dg.
\end{align*}
One can show by an argument similar to that in \citelist{\cite{BFG}*{Section 1}} (see also \cite{MWZ}*{Lemma 6.1}) the global integral $I(\varphi, \theta_\tau, s)$ is Eulerian in the new-way sense of \cite{PSR, BFG}. Namely for $\operatorname{Re}(s)\gg0$, $I(\varphi, \theta_\tau, s)$ unfolds to 
\begin{align*}
        I(\varphi, \theta_\tau, s) = 
        \int_{N_{(c^k)}(\A) \sm \GL_{kc}(\A)}
        H_{\varphi;k+r,c}(\diag(g, I_{rc}))
        W_{\theta_\tau;k,c}(g)
        \nu(g)^s \, dg,
    \end{align*}
    where
    \begin{align*}
        H_{\varphi;k+r,c}(h) = \int_{
        N_{(c^{k+r})}(\mathbf k) \sm N_{(c^{k+r})}(\A)
        } \varphi(uh) \psi_{k+r,c}(u)\, du, \quad 
        W_{\theta_\tau;k,c}(g) = \int_{
        N_{(c^k)}(\mathbf k) \sm N_{(c^k)}(\A)
        } \theta_\tau(vg) \psi_{k,c}(v)^{-1}\, dv,
    \end{align*}
    for $h \in \GL_{(k+r)c}(\A)$ and $g \in \GL_{kc}(\A)$.
In the local unramified setting, let $\pi$ be an irreducible unramified representation of $G_{(k+r)c}$ and let $x_0 \in \pi^{K_{(k+r)c}}$ be the normalised spherical vector in $\pi$. Let $H \in \operatorname{Hom}_{N_{(c^{k+r})}}(\pi, \psi_{k+r,c}^{-1})$ be a non-zero linear functional such that the function $g \mapsto H(\pi(g)x_0)$ is of moderate growth. Then
\begin{align*}
    H(\pi(ug\kappa) x_0) = \psi_{k+r, c}(u)^{-1} H(\pi(g) x_0), 
    && 
    u \in N_{(c^{k+r})}, g \in G_{(k+r)c}, \kappa \in K_{(k+r)c}.
\end{align*}
Recalling the notation in the earlier sections, the corresponding unramified local integral to be considered is 
\begin{align}
    \label{eqn: new-way GL unramified I}
    \mathcal Z(s; H(x_0), W_{k,c}^\circ)= \int_{N_{(c^k)}\sm G_{kc}}
    H(\pi(\diag(g, I_{rc}))x_0) W_{k,c}^\circ(g)\nu(g)^s \, dg.
\end{align}
Again as direct consequences of Theorem \ref{thm: main thm}, we have the following results.
\begin{prop}
    \label{prop: new-way GL unramified computation}
Let $\operatorname{Re}(s)\gg0$, the unramified local integral $\mathcal Z(s; H(x_0), W_{k,c}^\circ)$ evaluates to 
\begin{align*}
    \mathcal Z(s; H(x_0), W_{k,c}^\circ) = L\LL(s + \frac{(r-1)c + 1}{2} , \pi \tm \tau\RR) H(x_0).
\end{align*}
\end{prop}
\begin{proof}
The proof follows the same argument as the proof of Proposition \ref{prop: Kaplan's integral}.
    Let $\operatorname{Re}(s)\gg0$ and write $\tau = \Ind_{B_k}^{G_k}(\chi_1 \otimes \cdots \otimes \chi_k)$ for unramified characters $\chi_i$ satisfying $\prod_{i=1}^k \chi_i = \mathbf 1$. Then following the same argument as the proof of Proposition \ref{prop: Kaplan's integral} together with the $P_{(c^{k+r})}$-Iwasawa decomposition, we have $L(s, \pi \tm \tau) H(x_0)$ evaluating to 
    \begin{align*}
        \int_{G_c^{k+r}}
        &H(\pi(\diag(m_1,\dots, m_{k+r}))x_0)
        \D_{P_{(c^{k+r})}}(\diag(m_1,\dots, m_{k+r}))^{-1}\\
        \tm&
        \LL[
        \int_{N_{(c^{k+r})}}
        (\Delta_{\chi_1,s,(k+r)c} \ast \cdots \ast \Delta_{\chi_k,s,(k+r)c})
        (u \diag(m_1,\dots, m_{k+r})) 
        \psi_{k+r,c}(u)^{-1}\, du
        \RR]\, dm_i.
    \end{align*}
    Moreover for $a \in G_{kc}$ and $m_{k+1},\dots, m_{k+r} \in G_c$, we apply Lemma \ref{lem: generating function lemma} successively $r$ many times, and then Theorem \ref{thm: main thm} to obtain
    \begin{equation*}
        \begin{aligned}
            \int_{N_{(c^{k+r})}}
            &(\Delta_{\chi_1,s,(k+r)c} \ast \cdots \ast \Delta_{\chi_k,s,(k+r)c})
            (u\diag(a,m_{k+1},\dots, m_{k+r}))
            \psi_{k+r, c}(u)^{-1}\, du\\
            =&\LL( \prod_{i=k+1}^{k+r} 1_{K_c}(m_i) \RR)
            \e(E(c,kc)a) \nu(a)^{s+rc/2 + (c-1)/2} W_{k,c}^\circ(a).
        \end{aligned}
    \end{equation*}
    Thus using this identity for $a = \diag(m_1,\dots, m_k)$ we have $L(s, \pi \tm \tau) H(x_0)$ evaluating to
    \begin{align*}
        &\int_{G_c^{k+r}}
        H(\pi(\diag(m_1, \dots, m_{k+r}))x_0)
        \D_{P_{(c^{k+r})}}
        (\diag(m_1, \dots, m_{k+r}))^{-1}\LL( \prod_{i=k+1}^{k+r} 1_{K_c}(m_i) \RR)\\
        \tm&
        \e(E(c, kc) \diag(m_1,\dots, m_k))
        W_{k,c}^\circ(\diag(m_1,\dots, m_k))
        \nu(\diag(m_1,\dots, m_k))^{s+rc/2 + (c-1)/2}\, dm_i.
    \end{align*}
Furthermore from a similar argument for the proof of \eqref{eqn: support condition I}, we have the following support condition $\e(E(c,kc) a)
        H(\pi(\diag(a, I_{rc}))x_0)
        =
        H(\pi(\diag(a, I_{rc}))x_0)$ for all $a \in G_{kc}$. Then, the above expression simplifies to
        \begin{equation}
        \label{eqn: new-way final}
            \begin{aligned}
                \int_{G_c^k}
        H(&\pi(\diag(m_1,\dots, m_k, I_{rc}))x_0)
        W_{k,c}^\circ(\diag(m_1,\dots, m_k))\\
        \tm&
        \D_{P_{(c^k)}}(\diag(m_1,\dots, m_k))^{-1}
        \nu(\diag(m_1,\dots, m_k))^{s-rc/2 + (c-1)/2}\, dm_i.
            \end{aligned}
        \end{equation}
    On the other hand, using the integral representation for $\calZ(s - rc/2 + (c-1)/2;H(x_0), W_{k,c}^\circ)$ in \eqref{eqn: new-way GL unramified I} and proceeding with the $P_{(c^k)}$-Iwasawa decomposition of $G_{kc}$ we obtain precisely \eqref{eqn: new-way final}.  This completes the proof.
\end{proof}

\end{document}